\documentclass[12pt]{amsart}

\usepackage{amsmath}
\usepackage{epsfig,amsthm}

\usepackage[all]{xy}
\usepackage{amssymb}
\usepackage{mathrsfs}
\usepackage[noadjust]{cite}
\usepackage{hyperref}
\usepackage{amsfonts}
\usepackage{mathdots}
\usepackage{todonotes}
\usepackage{bm}
\usepackage{tikz-cd}

\usepackage{tikz}

\theoremstyle{plain}
\newtheorem{thm}{Theorem}[section]
\newtheorem{prop}[thm]{Proposition}
\newtheorem{lem}[thm]{Lemma}
\newtheorem{cor}[thm]{Corollary}

\theoremstyle{remark}
\newtheorem{rem}[thm]{Remark}

\theoremstyle{definition}
\newtheorem{defn}[thm]{Definition}

\newtheorem{eg}[thm]{Example}

\theoremstyle{conjecture}

\newcommand{\Ku}{\mathcal{K}u}

\def\Hom{\mathrm{Hom}}

\def\Jac{\mathrm{Jac}}

\def\gcd{\operatorname{gcd}}

\def\HH{\mathrm{HH}}

\def\Id{\mathrm{Id}}

\def\Perf{\mathrm{Perf}}

\DeclareMathOperator{\Ext}{Ext}
\DeclareMathOperator{\Tor}{Tor}
\DeclareMathOperator{\Spec}{Spec}
\DeclareMathOperator{\End}{End}

\DeclareMathOperator{\Ob}{Ob}
\DeclareMathOperator{\id}{id}

\title{Hochschild cohomology of Kuznetsov component over a field of mixed characteristic}
\author{Xun Lin and Hongze Tan}
\address{School of Science and Engineering, The Chinese University of Hong Kong, Shenzhen, Shenzhen, Guangdong 518172, China}
\email{lin-x18@tsinghua.org.cn}
\address{Stable AI, Beijing, Haidian district, China}
\email{1901210072@pku.edu.cn}
\begin{document}
\maketitle

\begin{abstract}
    Let $X$ be smooth quartic hypersurface in $\mathbb{P}_{k}^{4t+1}$, where $t$ is a positive integer. Assume the characteristic of the field $k$ is not $2$ and $3$. In this note, we compute the dimension of the Hochschild cohomology of the Kuznetsov component of $X$. 
\end{abstract}

\section{Introduction}
    Throughout this article, we assume the field $k$ is algebraically closed. Let $X$ be a degree $d$ smooth hypersurfaces in projective space $\mathbb{P}^{n}_{k}$. According to \cite{Kuz19}, the bounded derived category of $X$ splits into the following semi-orthogonal components:
   $$D^{b}(X) = \big\langle \mathcal{K}u(X),\, \mathcal{O}_{X},\, \mathcal{O}_{X}(1),\, \dots,\, \mathcal{O}_{X}\bigl( {\textstyle n - d } \bigr) \big\rangle,$$
   and the non-trivial component is the Kuznetsov component of $X$. It admits a Serre functor $S$ such that $S^{\frac{d}{c}}\cong[\frac{(d-2)(n+1)}{c}]$, where $c=gcd(d,n+1)$. The resulting Hochschild groups are tightly related to the Jacobian ring via HKR-type and Griffiths-type descriptions if $k=\mathbb{C}$, see \cite{BFK14}.
   
Since the Hochschild homology is additive with respect to semi-orthogonal decomposition, the computation of Hochschild homology of $\mathcal{K}u(X)$ is equivalent to the computation of Hochschild homology of $X$. However, the Hochschild cohomolgy is not additive with respect to semi-orthogonal decomposition, the computation is much harder. By Orlov's theorem, $\mathcal{K}u(X)$ is equivalent to a matrix factorization category. If $\operatorname{char}(k)=0$, we are able to compute the Hochschild cohomology of the matrix factorization category \cite{BFK14}. It is mysterious when the characteristic of the field $k$ is positive. 

    Fix an integer $t \ge 1$, and consider a smooth quartic hypersurface $X \subset \mathbb{P}_k^{4t+1}$ defined over a base field $k$ whose characteristic is not equal to $2$ and $3$. In this note, we compute the dimension of the Hochschild cohomology of $\mathcal{K}u(X)$. Before stating the main theorem, we define some notations. Let $g$ be a homogeneous polynomial in $\mathbb{C}[x_{0},x_{1},\cdots,x_{n}]$ with isolated singularity at $0\in \mathbb{C}^{n+1}$. Define the Jacobian algebra $Jac(g):=\frac{\mathbb{C}[x_{0},x_{1},\cdots,x_{n}]}{\langle\frac{\partial g}{\partial x_{0}}, \frac{\partial g}{\partial x_{1}}, \cdots, \frac{\partial g}{\partial x_{n}}\rangle}$. It is a finite dimensional $\mathbb{C}$-algebra. The dimension is invariant under different choices of $g$; it is determined by $n$ and $\deg(g)$. Let $d$ be the degree of $g$. We write $N^{d}_{r}:=\dim_{\mathbb{C}}Jac(g)_{r}$ as the dimension of the degree $r$ subspace of the Jacobian algebra $Jac(g)$.

\begin{thm}\label{thm:mainintro}
Assume $\mathrm{char}(k) \neq 2,3$. Suppose we have a smooth quartic hypersurface $X\subset \mathbb{P}^{4t+1}_{k}$, which is defined by a homogeneous polynomial $f$, with $t\geq 1$.  Then the Hochschild cohomology of the Kuznetsov component $\Ku(X)$ is concentrated in even degrees, and for every positive integer $n$ one has
\[
\dim_{k}\HH^{2n}(\Ku(X))=N^{4}_{4n}.
\]
In particular these dimensions depend only on $t$ and $n$.
\end{thm}

In the special case $t=1$, i.e. for quartic fourfolds, the equality above gives
\[
\dim_{k} \HH^{2}(\Ku(X))=\dim_{\mathbb{C}} \Jac(f)_{4}=90,
\]
which is consistent with the computation proved by Perry for quartic fourfolds in a somewhat different formalism; see \cite[Section~6]{perry}. Furthermore, Theorem~\ref{thm:mainintro} complete the computation of the dimesnsion of the Hochschild cohomology of $\mathcal{K}u(X)$ in \cite[Section 6]{perry}.

The proof strategy of Theorem~\ref{thm:mainintro} is conceptually the same with Perry's computation for quartic fourfold:
\\ (i) Compute Hochschild homology of $\Ku(X)$ and related double cover categories using additivity with respect to a semiorthogonal decomposition.
\\(ii) Convert Hochschild homology to Hochschild cohomology using the Calabi--Yau structure coming from the Serre functor.
\\(iii) Compute the Hochschild cohomology of the equivariant category, which connects Hochschild (co)homology of $\mathcal{K}u(X)$ and the related double cover.
\\(iv) Prove that the number $h^{p}(X,\Omega^{q}_{X})$ is independent of the characteristic of the field $k$.
\\(v) Compute the remaining Hodge numbers via Griffiths-type descriptions in terms of the Jacobian ring.

\section{Homotopic theory of dg categories}

\subsection{Homotopic theory of dg categories}

The derived category alone is not the correct object for Hochschild theory.  One needs an enhancement that remembers higher homotopies.  This is the role of dg categories; see Keller's survey \cite{kellerDG} and Belmans' memoir \cite{belmansMemoire}.

\begin{defn}[Dg category]
Let $\mathcal{C}$ be a category. We call $\mathcal{C}$ a \textbf{dg category} over $k$ if it is enriched in complexes of $k$-vector spaces. Thus for any $A,B\in \mathcal{C}$, one has a complex $\Hom_{\mathcal{C}}(A,B)$, and composition is a morphism of complexes satisfying the usual associativity and unit axioms.
\end{defn}

Any $k$-linear category can be regarded as a dg category whose Hom-complexes are placed in degree $0$ (with zero differential), while the category of complexes over an abelian category provides the most familiar class of nontrivial examples.

To a dg category $\mathcal{C}$ one associates the degree-zero cycle category $Z^{0}(\mathcal{C})$ and the homotopy category $H^{0}(\mathcal{C})$.  The latter is triangulated whenever $\mathcal{C}$ is pretriangulated.  In this sense dg categories are enhancements of triangulated categories.

\begin{defn}[Dg functor]
\label{def:dg_functor}
Let $k$ be a commutative ring. Given two dg categories over $k$, denoted by $\mathcal{C}$ and $\mathcal{D}$. The following prescriptions give a \textbf{dg functor} $F \colon \mathcal{C} \to \mathcal{D}$:
\begin{enumerate}
    \item \textbf{On objects:} For every $X \in \Ob(\mathcal{C})$, one specifies an object $F(X)$ of $\mathcal{D}$.
    \item \textbf{On morphisms:} For any two objects $X, Y \in \Ob(\mathcal{C})$, one assigns a morphism of cochain complexes of $k$-modules
    \[
        F_{X,Y} \colon \Hom_{\mathcal{C}}^\bullet(X, Y) \longrightarrow \Hom_{\mathcal{D}}^\bullet(F(X), F(Y)).
    \]
\end{enumerate}

These assignments must obey the compatibilities listed below:
\begin{itemize}
    \item \textbf{Preservation of degree:} For any homogeneous morphism $f \in \Hom_{\mathcal{C}}^n(X, Y)$, its image $F(f)$ belongs to $\Hom_{\mathcal{D}}^n(F(X), F(Y))$.
    \item \textbf{Compatibility with differentials:} For any homogeneous morphism $f \in \Hom_{\mathcal{C}}^n(X, Y)$, one has
    \[
        F(d_{\mathcal{C}}(f)) = d_{\mathcal{D}}(F(f)).
    \]
    \item \textbf{Preservation of identities:} For any object $X \in \Ob(\mathcal{C})$, one has
    \[
        F(\id_X) = \id_{F(X)},
    \]
    where $\id_X \in \Hom_{\mathcal{C}}^0(X, X)$ and $\id_{F(X)} \in \Hom_{\mathcal{D}}^0(F(X), F(X))$.
    \item \textbf{Preservation of composition:} For any composable homogeneous morphisms $f \in \Hom_{\mathcal{C}}^n(X, Y)$ and $g \in \Hom_{\mathcal{C}}^m(Y, Z)$, one has
    \[
        F(g \circ f) = F(g) \circ F(f).
    \]
\end{itemize}
\end{defn}

\begin{defn}[Dg module]
Let \(C_{dg}(k)\) denote the dg category of complexes of \(k\)-vector spaces. A \textbf{right dg \(\mathcal{C}\)-module} is a dg functor \(M: \mathcal{C}^{op} \to C_{dg}(k)\). The dg category of right dg \(\mathcal{C}\)-modules is denoted by \(C_{dg}(\mathcal{C})\). Its homotopy category is denoted by $H(\mathcal{C})$, and the derived category $D(\mathcal{C})$ is obtained by inverting quasi-isomorphisms.
\end{defn}

The representable modules $h_{A}=\Hom_{\mathcal{C}}(-,A)$ play the role of free modules.  They are compact objects in $D(\mathcal{C})$, and the derived category is generated by them.

\begin{defn}
Given a dg functor $F\colon \mathcal{C}\to \mathcal{D}$. It is called a \textbf{quasi-equivalence} if it yields quasi-isomorphisms on every Hom-complex and the induced functor $H^{0}(F) \colon H^{0}(\mathcal{C}) \to H^{0}(\mathcal{D})$ is an equivalence. 

It is termed a \textbf{Morita equivalence} when the associated functor between derived categories
\[
D(\mathcal{C}) \longrightarrow D(\mathcal{D})
\]
is an equivalence.
\end{defn}

The homotopy theory of dg categories is controlled by model structures.  For the present note, the only facts we need are the following.

\begin{enumerate}
    \item The category of small dg categories carries a model structure in which the class of weak equivalences is taken to be the quasi
    equivalence.
    \item Passing from dg categories to derived categories is compatible with this homotopy theory.
    \item The tensor product of dg categories admits a derived internal Hom, and this is the correct setting for endomorphism dg categories of exact functors.
\end{enumerate}

\subsection*{Derived Morita theory in practice}
Derived Morita theory says that a large class of triangulated categories may be presented as derived categories of dg algebras or of dg categories with finitely many objects.  Concretely, if $G$ is a classical generator of a smooth proper dg category $\mathcal C$, then the dg endomorphism algebra $A=R\,\End(G)$ determines $\mathcal C$ up to Morita equivalence, and
\[
\mathcal C\simeq \Perf(A).
\]
It converts geometric categories into explicit algebraic models on which Hochschild invariants can often be computed.

%Belmans proves this in the language of dg categories, and it is exactly the form used by Perry for categories with group actions.

%\subsection*{Why enhancements are necessary}
%Two triangulated categories may be equivalent while carrying different enhancement-sensitive higher structures.  For ordinary numerical invariants, such as the Euler form, the triangulated category may be enough; for Hochschild cochains, cyclic homology, and deformation theory, the dg enhancement is essential.  This is why the present paper repeatedly moves back and forth between the geometric triangulated category and its enhanced dg avatar.

\subsection*{Quasi-functors and internal Homs}
When one applies homotopy theory to dg categories, a significant consequence is that the derived internal Hom between two dg categories can be represented by a dg category of right quasi-representable bimodules. In practice, this means that exact functors between enhanced derived categories can themselves be organized into a dg category.  The heuristic formula is
\[
\mathbf{R}\underline{\Hom}(\mathcal C,\mathcal D)\simeq \mathrm{QFun}(\mathcal C,\mathcal D),
\]
where the right-hand side denotes a dg category of quasi-functors.

\subsection*{Smoothness and properness}
A small dg category $\mathcal C$ is called \textbf{proper} if each Hom-complex has finite-dimensional total cohomology; we call it \textbf{smooth} if the diagonal bimodule is perfect as a bimodule over $\mathcal C^{op}\otimes \mathcal C$.  For smooth projective varieties, the dg enhancement of $\Perf(X)$ is smooth and proper.  

\section{Hochschild (co)homology of dg categories}

We now recall the definition of Hochschild (co)homology of algebra. A good reference is Belmans' lecture notes \cite[Chapters~I and II]{belmansHH}.

Give a $k$-algebra $A$, and let $A^e = A \otimes_k A^{op}$ be the enveloping algebra  of $A$ (which allows us to naturally view $A$-bimodules as left $A^e$-modules). The bar resolution of $A$ as an $A$-bimodule, denoted by $C_\bullet^{bar}(A)$, is the complex
\[
  \cdots \longrightarrow A^{\otimes 4} \longrightarrow A^{\otimes 3} \longrightarrow A^{\otimes 2} \longrightarrow A \longrightarrow 0,
\]
where the $n$-th degree chain module is given by $C_n^{bar}(A) = A^{\otimes n+2}$, equipped with the standard alternating differential.

\begin{defn}[Hochschild (co)homology]
Given an $A$-bimodule $M$. We define the \textbf{Hochschild chain complex} of $A$ with coefficients in $M$ to be
\[
C_{\bullet}(A,M)=M\otimes_{A^{e}} C^{bar}_{\bullet}(A),
\]
and its homology denoted by $\HH_{\bullet}(A,M)$ is the \textbf{Hochschild homology}.
We define the \textbf{Hochschild cochain complex} to be
\[
C^{\bullet}(A,M)=\Hom_{A^{e}}(C^{bar}_{\bullet}(A),M),
\]
and its cohomology denoted by $\HH^{\bullet}(A,M)$ is the \textbf{Hochschild cohomology}.
When $M=A$ we write simply $\HH_{\bullet}(A)$ and $\HH^{\bullet}(A)$.
\end{defn}

A standard calculation identifies these groups with derived functors over the enveloping algebra:
\[
\HH_{n}(A,M)\cong \Tor^{A^{e}}_{n}(A,M),\qquad \HH^{n}(A,M)\cong \Ext^{n}_{A^{e}}(A,M).
\]
The same philosophy extends to dg categories, where the diagonal bimodule replaces the algebra $A$ itself.

\begin{prop}
The low-degree Hochschild cohomology of an algebra has the following interpretation:
\begin{align*}
\HH^{0}(A)&\cong Z(A),\\
\HH^{1}(A)&\cong \mathrm{Der}(A)/\mathrm{Inn}(A),
\end{align*}
and $\HH^{2}(A)$ classifies first-order flat deformations of the multiplication on $A$ up to equivalence.
\end{prop}

\begin{proof}
The first two statements are immediate from the explicit Hochschild differential.  The deformation-theoretic interpretation of $\HH^{2}(A)$ is classical and is explained in \cite[Sections~1.3 and 5]{belmansHH}.
\end{proof}

Let $\mathcal{A}$ be a small dg category. By correpondence of quasi-functor and internal Homs, we regard $Id_{\mathcal{A}}$ as the quasi functor corresponds to $\mathcal{A}- \mathcal{A}$ bimodule $\mathcal{A}$. When $\mathcal{A}$ admit a Serre fuctor which is the case for dg enhancement of $D^{b}(X)$, we write $S_{\mathcal{A}}$ as the quasi functor that corresponds to a $\mathcal{A}-\mathcal{A}$ bimodule.
\begin{defn}
    We define,
    \begin{enumerate}
        \item the Hochschild cohomology of $\mathcal{A}$ as $HH^{m}(\mathcal{A})=Hom(Id_{\mathcal{A}}, Id_{\mathcal{A}}[m])$
        \item the Hochschild homology of $\mathcal{A}$ as 
        $HH_{m}(\mathcal{A})=Hom(S^{-1}_{\mathcal{A}}, Id_{\mathcal{A}}[m])$.
    \end{enumerate}   
\end{defn}

\begin{eg}
 Let $D^{b}_{dg}(X)$ be a dg enhancement of $D^{b}(X)$.
 Let $\Delta : X\hookrightarrow X\times X$ be the diagonal embedding. The Serre functor corresponds to the Kernel $\Delta_{\ast}\omega_{X}[n]$. The identity funtor corresponds to the Kernel $\Delta_{\ast}\mathcal{O}_{X}$. Then,
 \begin{enumerate}
     \item $HH^{m}(D^{b}_{dg}(X))\cong Hom_{D^{b}(X\times X)}(\Delta_{\ast}\mathcal{O}_{X},\Delta_{\ast}\mathcal{O}_{X}[m])$
     \item $HH_{m}(D^{b}_{dg}(X))\cong Hom_{D^{b}(X\times X)}(\Delta_{\ast}\mathcal{O}_{X},\Delta_{\ast}\omega_{X}[n+m])$
 \end{enumerate}
 Since there is a unique enhancement of $D^{b}(X)$, the isomorphism above can be a definition of Hochschild (co)homology of $X$.
\end{eg}

\begin{thm}[Morita invariance]
If two small dg categories are Morita equivalent, then they have isomorphic Hochschild homology and Hochschild cohomology.
\end{thm}

\begin{proof}
See \cite[Section~5]{kellerDG} and \cite[Theorem~5.16]{belmansMemoire}.  In the geometric case this expresses the fact that Hochschild invariants depend only on the enhanced derived category.
\end{proof}

Let $\mathcal{A}$ be a dg category. Assume the homotopic category $H^{0}(\mathcal{A})$ is a triangulated category. Let $\{\mathcal{A}_{1}, \mathcal{A}_{2},\cdots \mathcal{A}_{n}\}$ be a collection of dg subcategory.
\begin{thm}
   Suppose we have a semi-orthogonal decomposition of triangulated categories
   $$H^{0}(\mathcal{A})=\langle H^{0}(\mathcal{A}_{1}, H^{0}(\mathcal{A}_{2}),\cdots, H^{0}(\mathcal{A}_{n})) \rangle,$$ 
   then we have a decomposition of Hochschild homology,
   $$HH_{\ast}(\mathcal{A})\cong \bigoplus^{n}_{i=1} HH_{\ast}(\mathcal{A}_{i}).$$
\end{thm}
The Hochschild cohomology is not additive with respect to semi-orthogonal decomposition.

\section{Hochschild (co)homology, group action}

We need a comparison between Hochschild invariants of a category and those of its invariant category under a finite group action.  This is precisely the content of Perry's paper \cite{perry}.

Let $G$ be a finite group. Suppose that $\mathcal{C}$ is a $k$-linear dg category equipped with an action by $G$. We write $\mathcal{C}^{G}$ for the invariant category (or homotopy fixed points).

Perry defines Hochschild cohomology with coefficients in an endofunctor by
\[
\HH^{\bullet}(\mathcal{C},\varphi)=H^{\bullet}\bigl(\mathrm{Map}_{\mathrm{Fun}_{k}(\mathcal{C},\mathcal{C})}(\Id_{\mathcal{C}},\varphi)\bigr).
\]
When $\varphi=\Id_{\mathcal{C}}$ this is the usual Hochschild cohomology.

\begin{thm}\cite{perry}\label{thm:perrysplit}
Let $\mathcal{C}$ be a $k$-linear category with an action by a finite group $G$, and assume that $|G|$ is invertible in $k$.  Then there is a canonical decomposition
\[
\HH^{\bullet}(\mathcal{C}^{G})\cong \Bigl(\bigoplus_{g\in G}\HH^{\bullet}(\mathcal{C},\varphi_{g})\Bigr)^{G},
\]
where $\varphi_{g}$ is the autoequivalence corresponding to $g$ and the $G$-action on the right is induced by conjugation.
In particular $\HH^{\bullet}(\mathcal{C})^{G}$ is a direct summand of $\HH^{\bullet}(\mathcal{C}^{G})$.
\end{thm}

\begin{proof}
This is \cite[Theorem~4.4]{perry}.  
\end{proof}

\begin{rem}
    The case needed in this paper is $G=\mathbb{Z}/2\mathbb{Z}$.
\end{rem}
    
\begin{prop}\label{prop:serretrivial}
\cite{perry}Suppose that $\mathcal{C}$ is a proper $k$-linear category and let $S_{\mathcal{C}}$ denote its Serre functor. Then the associated morphism
\[
S_{\mathcal{C}\ast} \colon \HH^{\bullet}(\mathcal{C}) \longrightarrow \HH^{\bullet}(\mathcal{C})
\]
coincides with the identity.
\end{prop}

\begin{proof}
See \cite[Proposition~1.2 and Section~5]{perry}.  This is one of the key inputs in the fractional Calabi--Yau application.
\end{proof}

For later use we also recall Perry's convenient definition of Hochschild homology for a proper category endowed with a Serre functor:
\[
\HH_{\bullet}(\mathcal{C})=\HH^{\bullet}(\mathcal{C},S_{\mathcal{C}}).
\]
If $\mathcal{C}$ is Calabi--Yau of dimension $n$, so that $S_{\mathcal{C}}\cong [n]$, then there is a graded isomorphism
\[
\HH_{\bullet}(\mathcal{C})\cong \HH^{\bullet}(\mathcal{C})[-n].
\]

The case of a $\mathbb{Z}/2$-fractional Calabi--Yau category is exactly what appears for the Kuznetsov component of a quartic hypersurface.

\begin{cor}\cite{perry}\label{cor:perryfraccy}
Let $\mathcal{C}$ be proper and suppose its Serre functor is of the form
\[
S_{\mathcal{C}}\cong \sigma\circ [n],
\]
where $\sigma$ generates a $\mathbb{Z}/2\mathbb{Z}$-action on $\mathcal{C}$ and $\mathrm{char}(k)\neq 2$.
Then
\[
\HH^{\bullet}(\mathcal{C}^{\mathbb{Z}/2})\cong \HH^{\bullet}(\mathcal{C})\oplus \bigl(\HH_{\bullet}(\mathcal{C})^{\mathbb{Z}/2}[-n]\bigr).
\]
\end{cor}

\begin{proof}
This is the combination of \cite[Corollary~1.3, Lemma~6.5]{perry} with Proposition~\ref{prop:serretrivial}.
\end{proof}

\section{The HKR spectral sequence}

We now turn to the geometric incarnation of Hochschild theory. Suppose that $X$ is a smooth projective variety over $k$, and write $\Delta\colon X \hookrightarrow X\times X$ for the diagonal embedding. One geometric definition of Hochschild cohomology is
\[
\HH^{\bullet}(X)=\Ext^{\bullet}_{X\times X}(\Delta_{\ast}\mathcal{O}_{X},\Delta_{\ast}\mathcal{O}_{X}).
\]
More generally, for $\mathcal{F}\in D^{b}(X)$ one sets
\[
\HH^{\bullet}(X,\mathcal{F})=\Ext^{\bullet}_{X\times X}(\Delta_{\ast}\mathcal{O}_{X},\Delta_{\ast}\mathcal{F}).
\]
By Grothendieck duality this is compatible with the categorical definition of Hochschild homology when $\mathcal{F}=\omega_{X}$.

The local description of the diagonal yields the sheaf-theoretic identifications
\[
\mathcal{E}xt^{i}_{X\times X}(\Delta_{\ast}\mathcal{O}_{X},\Delta_{\ast}\mathcal{F})\cong \wedge^{i}T_{X}\otimes \mathcal{F},
\]
provided $\mathcal{F}$ is locally free.  Therefore one obtains the local-to-global spectral sequence
\begin{equation}\label{eq:LGspectral}
E_{2}^{s,t}=H^{s}(X,\wedge^{t}T_{X}\otimes \mathcal{F})\Longrightarrow \Ext^{s+t}_{X\times X}(\Delta_{\ast}\mathcal{O}_{X},\Delta_{\ast}\mathcal{F}).
\end{equation}

Taking $\mathcal{F}=\omega_{X}$ and using $\wedge^{t}T_{X}\otimes \omega_{X}\cong \wedge^{\dim X-t}\Omega^{1}_{X}$, one gets the Hochschild--Kostant--Rosenberg (HKR) spectral sequence
\begin{equation}\label{eq:HKRspectral}
E_{2}^{s,\dim X-t}=H^{s}(X,\Omega^{t}_{X})\Longrightarrow \HH_{s-t}(X).
\end{equation}

\subsection*{The affine HKR map}
In the affine smooth case, say $X=\Spec A$, the HKR map is given explicitly on chains by antisymmetrization:
\[
\varepsilon_{n}(a_{0}\,da_{1}\wedge\cdots\wedge da_{n})=
\sum_{\sigma\in S_{n}}\mathrm{sgn}(\sigma)
\,a_{0}\otimes a_{\sigma(1)}\otimes \cdots \otimes a_{\sigma(n)}.
\]
The projection in the opposite direction sends
\[
a_{0}\otimes a_{1}\otimes\cdots\otimes a_{n}
\mapsto a_{0}\,da_{1}\wedge\cdots\wedge da_{n}.
\]
When $A$ is smooth and the characteristic assumptions are satisfied, these maps are quasi-inverse.  %Belmans gives a detailed proof via the Koszul resolution; 
See \cite[Section~3]{belmansHH}.

\subsection*{Examples}
For projective space one has $h^{p,q}(\mathbb P^{n})=\delta_{p,q}$, so
\[
\HH_{0}(\mathbb P^{n})\cong k^{n+1},\qquad \HH_{i}(\mathbb P^{n})=0\ (i\neq 0).
\]
For a smooth curve $C$ of genus $g$,
\[
\HH_{-1}(C)\cong H^{1}(C,\mathcal O_{C}),\quad
\HH_{0}(C)\cong H^{0}(C,\mathcal O_{C})\oplus H^{1}(C,\Omega^{1}_{C}),\quad
\HH_{1}(C)\cong H^{0}(C,\Omega^{1}_{C}).
\]
These toy cases are useful sanity checks for the general formulas in the final chapter: exceptional objects contribute to degree $0$ only, while primitive Hodge theory is reflected in the nonzero off-diagonal Hochschild groups.

The general degeneration statement requires hypotheses on the characteristic.  In characteristic $0$ the HKR theorem gives an actual decomposition.  More generally, if $\dim(X)!$ is invertible in $k$, then one still has the decomposition on the level of graded vector spaces; see \cite[Theorem~4.8]{perry} and \cite[Chapter~III]{belmansHH}.  Since this note also deals with weighted hypersurfaces in positive characteristic, we keep the spectral sequence viewpoint and then isolate the weighted ingredients needed for the later argument.

\section{HKR isomorphism}

In this section we first recall the classical HKR comparison in the smooth case and then record the weighted projective input.

\begin{thm}[HKR for smooth varieties]\label{thm:HKRgeneral}
Let $k$ be a filed. Suppose that $X$ is a smooth projective variety over $k$ such that $\dim(X)! \in k$ is invertible.  Then there are graded vector space isomorphisms
\[
\HH^{n}(X)\cong \bigoplus_{p+q=n} H^{q}(X,\wedge^{p}T_{X}),
\qquad
\HH_{n}(X)\cong \bigoplus_{p-q=n} H^{q}(X,\Omega^{p}_{X}).
\]
\end{thm}

\begin{proof}
For algebras this goes back to Hochschild, Kostant, and Rosenberg.  For smooth projective varieties in the form used here see \cite[Section~11]{belmansHH} and \cite[Introduction and Section~6]{perry}.
\end{proof}

In this section, we study the HKR for hypersurface in wieghted projective space. We refer to \cite{Dolg82} for the introduction of weighted projective space and the hypersurfaces. Let $(a_{0},\dots,a_{n})$ be positive integers with
\[
\gcd(a_{0},a_{1}, \cdots, \hat{a_{i}}, \cdots, a_{n})=1.
\]
The weighted projective space $\mathbb{P}_{k}(a_{0},\dots,a_{n})$ is the quotient stack
\[
[(\mathbb A^{n+1}_{k}\setminus \{0\})/\mathbb G_{m}],
\]
where $\lambda\in \mathbb G_{m}$ acts by weight $a_{i}$ on $x_{i}$.  If
\[
S=k[x_{0},\dots,x_{n}],\qquad \deg(x_{i})=a_{i},
\]
then the corresponding coarse space is $\mathrm{Proj}(S)$. In this section, we write $\mathbb{P}(a_0,a_1,\cdots,a_n)_{k}$ as $\mathrm{Proj}(S)$. Let $M$ be a graded $S$ module. We write $M(n)$ as the graded $S$ module that $M(n)_{m}=M_{n+m}$. Similar with the projective space, a finitely generated graded $S$ module defines a coherent sheave $\hat{M}$ on $\mathrm{Proj}(S)$.

%Throughout this thesis, we assume the characteristic of the field $k$ is coprime to all $

Let $\Omega^{1}_{S}$ be the free graded $S$-module generated by $dx_{0},\dots,dx_{n}$, with $\deg(dx_{i})=a_{i}$. Define $\Omega^{p}_{S}=\bigwedge^{p}\Omega^{1}_{S}$. It is a free graded $S$ module that $\deg(dx_{i_1}\wedge dx_{i2}\wedge \cdots \wedge dx_{i_p})=\sum^{p}_{j=1}a_{i_j}$.  Contraction with the Euler vector field gives a morphism
\[
\Delta\colon \Omega^{p+1}_{S}\to \Omega^{p}_{S},
\]
which on basis elements is given by
\[
\Delta(dx_{i_{0}}\wedge \cdots \wedge dx_{i_{p}})=\sum_{j=0}^{p} (-1)^{j} x_{i_{j}}\,dx_{i_{0}}\wedge \cdots \wedge \widehat{dx_{i_{j}}}\wedge \cdots \wedge dx_{i_{p}}.
\]

Let $m$ be the ideal generated by $ x_{i}$. Since the sequence $( x_{0}, x_{1},\cdots,x_{n})$ is a regular sequence of $S$, we have the Koszul complex,
\begin{equation}\label{seq0}
 0\to \Omega_{S}^{n+1}\to^{\Delta} \Omega^{n}_{S}\to \cdots\to^{\Delta} \Omega^{1}_{S}\to^{\Delta} S\to S/m\to 0,   
\end{equation}
which is an exact sequence.

We write
\[
\underline{\Omega}^{p}_{S}=\ker(\Delta),
\]
and denote by $\underline{\hat{\Omega}}^{p}_{S}$ the associated sheaf on the weighted projective space $\mathrm{Proj}(S)$.

\begin{prop}(\cite[Section 2.1.4]{Dolg82})
The weighted projective version of the Euler sequence gives short exact sequences
\begin{equation}\label{seq1}
0\longrightarrow \underline{\hat{\Omega}}^{p}_{S}\longrightarrow \hat{\Omega}^{p}_{S}\longrightarrow \underline{\hat{\Omega}}^{p-1}_{S}\longrightarrow 0.
\end{equation}  
\end{prop}

\begin{proof}
Follows from the exact sequence \ref{seq0}.    
\end{proof}

Let $U$ be the maximal open subscheme of $\mathbb{P}_{k}(a_{1},a_{2},\cdots,a_{n})$ such that \begin{enumerate}
     \item the sheaf $\mathcal{O}_{U}(1)$ is invertible
     \item for any positive integer $m$, we have isomorphism $\mathcal{O}_{U}(m)\cong \mathcal{O}_{U}(1)^{\otimes m}$.
 \end{enumerate}
 By \cite[Theorem 1.7]{Mor75}, $U=\mathbb{P}_{k}(a_{0},a_{2},\cdots,a_{n})\setminus \cup_{k\geq 2} S_{k}$, where $S_{k}=V\{x_{i}\vert k\nmid a_{i}\}$. 
 
\begin{lem}\label{codim2}
 We have $Codim(U,\mathbb{P}_{k}(a_{0},a_{1},\cdots,a_{n}))\geq 2$
\end{lem}

\begin{proof}
 Since $gcd(a_{0},a_{1},\cdots,\hat{a_{i}},\cdots, a_{n})=1$, $Codim(S_{k},\mathbb{P}_{k}(a_{0},a_{1},\cdots,a_{n}))\geq 2$.   
\end{proof}

%If $U$ is the smooth locus of $\mathbb{P}_{k}(a_{0},\dots,a_{n})$, then the sheaf $\underline{\hat{\Omega}}^{p}_{S}$ agrees with the reflexive extension of $\Omega^{p}_{U}$.

\begin{lem}\label{lempushforward}
Assume $\operatorname{Char}(k)$ is co-prime to $a_{i}$ for $i=0,1\cdots,n$. Let $j\colon U\hookrightarrow \mathbb{P}_{k}(a_{0},\dots,a_{n})$ be the inclusion.  Then
\[
\underline{\hat{\Omega}}^{p}_{S}\cong j_{\ast}\Omega^{p}_{U}.
\]
\end{lem}

\begin{proof}
See \cite[Section 2.2.4]{Dolg82}. The result is true for smooth open subvariety  of $\mathbb{P}_{k}(a_{0},a_{1},\cdots,a_{n})$ that the dimension of the complement is greater or equal to $2$. Then the result follows from the Lemma~\ref{codim2}.
\end{proof}

The next two statements are the weighted analogues of the cohomology of differential forms on ordinary projective space and of Bott vanishing.

\begin{lem}\label{fakeprojective}
For all $0\leq p,q\leq n$ one has
\[
H^{q}(\mathbb{P}_{k}(a_{0},\dots,a_{n}),\underline{\hat{\Omega}}^{p}_{S})\cong
\begin{cases}
 k & \text{if }p=q,\\
 0 & \text{otherwise.}
\end{cases}
\]
\end{lem}

\begin{proof}
See \cite[Section 2.3.2 ]{Dolg82}.
\end{proof}

\begin{prop}[Weighted Bott--Steenbrink vanishing]\label{bott}
For $j\geq 1$ and every $n\geq 1$, one has
\[
H^{j}(\mathbb{P}_{k}(a_{0},\dots,a_{n}),\underline{\hat{\Omega}}^{i}_{S}(n))=0.
\]
\end{prop}

\begin{proof}
See \cite[Section 2.3.4]{Dolg82}.
\end{proof}
In the following, we assume $\operatorname{Char}(k)$ is co-prime to $a_{i}$ for $i=0,1,\cdots,n$. Let $X$ be a degree $d$ smooth hypersurface in $\mathbb{P}_{k}(a_{0},a_{1},\cdots,a_{n})$(as smooth stack) defined by $f$. In this paper, we assume $X\subset U$. Following \cite{Dolg82}, we construct a resolution of $\Omega^{i}_{X}$. We start with a useful lemma.
\begin{lem}\label{exactforms}
    Let $\mathcal{F}$, $\mathcal{G}$, and $\mathcal{H}$ be locally free sheaves on an algebraic variety $Z$. Suppose there is an exact sequence,
    $$0\rightarrow \mathcal{F}\rightarrow \mathcal{G}\rightarrow \mathcal{H}
    \rightarrow 0.$$
    Assume the rank of $\mathcal{F}$ is one. Then there is a natural exact sequence of locally free sheaves for any integer $p$,
    $$0\rightarrow \mathcal{F}\otimes \wedge^{p-1}\mathcal{H}\rightarrow \wedge^{p}\mathcal{G}\rightarrow \wedge^{p}\mathcal{H}\rightarrow 0.$$
\end{lem}

\begin{proof}
See \cite[Proposition 17.1.2]{Donu}.
\end{proof}

Consider the conormal exact sequence, 
\begin{align*}
    0\rightarrow \mathcal{O}_{X}(-d)\rightarrow \Omega^{1}_{U}\otimes \mathcal{O}_{X}\rightarrow \Omega^{1}_{X}\rightarrow 0
\end{align*}

According to Lemma \ref{exactforms}, there are exact sequences for any integer $p$,
\begin{align*}
0\rightarrow \Omega^{p-1}_{X}\rightarrow \Omega^{p}_{U}(d)\vert_{X}\rightarrow \Omega^{p}_{X}(d)\rightarrow 0.    
\end{align*}

\begin{align*}
    0\rightarrow \Omega^{p}_{X}(d)\rightarrow \Omega^{p+1}_{U}(2d)\vert_{X}\rightarrow \Omega^{p+1}_{X}(2d)\rightarrow 0.  
\end{align*}
Thus, we have an exact sequence for any integer $p$,
\begin{align}
\label{seq2}
    0\rightarrow \Omega^{p}_{X}\rightarrow \Omega^{p+1}_{U}\vert_{X}(d)\rightarrow \Omega^{p+2}_{U}\vert_{X}(2d)\rightarrow \cdots 
\end{align}

According to Lemma \ref{lempushforward}, $\underline{\hat{\Omega}^{p}_{S}}(i)\vert_{U}\cong \Omega^{p}_{U}(i)$(here we use $\operatorname{Char}(k)$ is co-prime to $a_{i}$ for $i=0,1,\cdots,n$). For brevity, denote $j:X\hookrightarrow\mathbb{P}_{k}(a_{0},a_{1},\cdots,a_{n})$. Then, we have an exact sequence for any integer $p\geq 0,s>0$,
\begin{align}\label{seq3}
    0\rightarrow \underline{\hat{\Omega}^{p}_{S}}((s-1)d)\rightarrow^{\cdot f} \underline{\hat{\Omega}^{p}_{S}}(sd)\rightarrow j_{\ast}\Omega^{p}_{U}\vert_{X}(sd)\rightarrow 0.
\end{align}
The following Proposition shows that the exact sequence \ref{seq2} gives an acyclic resolution of $\Omega^{p}_{X}(d)$.
\begin{prop}\label{acyclicresolution}
  For any integer $q>0,s\geq 2$, 
  $$H^{q}(X,\Omega^{p}_{U}\vert_{X}(sd))=0.$$
\end{prop}

\begin{proof}
    By exact sequence (\ref{seq3}), we have a long exact sequence,
    \begin{align*}
       H^{q}( \underline{\hat{\Omega}^{p}_{S}}(sd))\rightarrow H^{q}(X,\Omega^{p}_{U}\vert_{X}(sd)) \rightarrow     H^{q+1}( \underline{\hat{\Omega}^{p}_{S}}((s-1)d))\rightarrow H^{q+1}( \underline{\hat{\Omega}^{p}_{S}}(sd))
    \end{align*}

    By Bott-Steenbrink vanishing, namely Proposition \ref{bott}, $H^{q}( \underline{\hat{\Omega}^{p}_{S}}(sd))\cong H^{q+1}( \underline{\hat{\Omega}^{p}_{S}}(sd))=0$. Hence, $ H^{q}(X,\Omega^{p}_{U}\vert_{X}(sd))\cong H^{q+1}( \underline{\hat{\Omega}^{p}_{S}}((s-1)d))$. 
    If $s\geq 2$, then $H^{q+1}( \underline{\hat{\Omega}^{p}_{S}}((s-1)d))=0$ by the Bott-Steenbrink vanishing. 
\end{proof}

Let $s=1$ in the sequence (\ref{seq3}). We have,
$$0\rightarrow \underline{\hat{\Omega}^{p+1}_{S}}\rightarrow^{\cdot f} \underline{\hat{\Omega}^{p+1}_{S}}(d)\rightarrow j_{\ast}\Omega^{p+1}_{U}\vert_{X}(d)\rightarrow 0. $$
Then, by Proposition \ref{bott}, we have an isomorphism,
$$H^{q}(X,\Omega^{p+1}_{U}\vert_{X}(d))\cong H^{q+1}(\underline{\hat{\Omega}^{p+1}_{S}}).$$
By sequence (\ref{seq2}), we have a natural map $H^{q}(X,\Omega^{p}_{X})\rightarrow H^{q}(X,\Omega^{p+1}_{U}\vert_{X}(d))$, and hence a map $H^{q}(X,\Omega^{p}_{X})\rightarrow H^{q+1}(\underline{\hat{\Omega}^{p+1}_{S}})$ by composition.
\begin{thm}\cite[Section 4.2.2]{Dolg82}(Weak Lefchetzs theorem)\label{weaklmap}
The map
$$H^{q}(X,\Omega^{p}_{X})\rightarrow H^{q+1}(\underline{\hat{\Omega}^{p+1}_{S}})$$
is an isomorphism if $p+q>n-1$.
\end{thm}

\begin{proof}
We have the long exact sequence,
$$H^{q-1}(X,\Omega^{p+1}_{X}(d))\rightarrow H^{q}(X,\Omega^{p}_{X})\rightarrow H^{q}(X,\Omega^{p+1}_{U}(d)\vert_{X})\rightarrow H^{q}(X,\Omega^{p+1}_{X}(d)).$$
We have an acyclic resolution by Proposition \ref{acyclicresolution},
$$0\rightarrow \Omega^{p+1}_{X}(d)\hookrightarrow \Omega^{p+2}_{U}(2d)\vert_{X}\rightarrow \Omega^{p+3}_{U}(3d)\vert_{X}\rightarrow \cdots \rightarrow \Omega^{n}_{U}((n-p)d)\vert_{X}\rightarrow 0.$$
Since $p+q>n-1$, then $q>n-1-p$, and $q-1>n-p-2$. Therefore, $H^{q-1}(X,\Omega^{p+1}_{X}(d))\cong H^{q}(X,\Omega^{p+1}_{X}(d))\cong 0$. Thus, we have the isomorphism $H^{q}(X,\Omega^{p}_{X})\cong H^{q+1}(\underline{\hat{\Omega}^{p+1}_{S}})$
\end{proof}

\begin{prop}\label{weaklf}
 We have $H^{q}(X,\Omega^{p}_{X})=\delta_{p,q}$ if $p+q\neq n-1$.   
\end{prop}

\begin{proof}
 By Serre duality, we may assume $p+q> n-1$.  According to Theorem \ref{weaklmap}, the natural morphism
 $$H^{q}(X,\Omega^{p}_{X})\rightarrow H^{q+1}(\mathbb{P},\underline{\hat{\Omega}^{p+1}_{S}})$$
 is an isomorphism if $q+1+p>n$. Then the statement follows by the Proposition \ref{fakeprojective}.
\end{proof}

\begin{prop}\label{eulercharacteristic}
  For any integer $n$, the Euler number of $\Omega^{p}_{X}(n)$ is independent of the characteristic of the field $k$.  
\end{prop}

\begin{proof}
  %According to \cite{}, $X$ can be lifted to character zero. Namely, there is a discrete valuation ring $R$ such that the character of the fractional field is zero, the residul field is $k$, and there is a smooth family $\mathcal{X}\rightarrow R$ such that the special fiber $\mathcal{X}_{s}\cong X$. The relative differential $\Omega^{p}_{\mathcal{X}/R}$ is flat over $R$. Thus the Euler number $\mathcal{X}(\Omega^{p}_{X})=\mathcal{X}(\Omega^{p}_{\mathcal{X}_{K}})$. Since the character of $K$ is zero, the Euler number dependents on the degree and the weights, and is independent of the character of the field $k$.
 First, restricts the exact sequence (\ref{seq1}) to the smooth locus $U$. By Lemma \ref{lempushforward}, we have an exact sequence,
 \begin{align}\label{seq4}
     0\rightarrow \Omega^{p}_{U}\rightarrow \wedge^{p}(\oplus_{i}\mathcal{O}_{U}(-a_{i}))\rightarrow \Omega^{p-1}_{U}\rightarrow 0.
 \end{align}
 Since each term in the above exact sequence is locally free, restricts to the smooth hypersurface $X\subset U$, we have an exact sequence,
 \begin{align}\label{seq5}
     0\rightarrow \Omega^{p}_{U}\vert_{X}\rightarrow \wedge^{p}(\oplus_{i}\mathcal{O}_{X}(-a_{i}))\rightarrow \Omega^{p-1}_{U}\vert_{X}\rightarrow 0.
 \end{align}
Next, we have an conormal exact sequence,
\begin{align}\label{seq6}
    0\rightarrow \mathcal{O}_{X}(-d)\rightarrow \Omega^{1}_{U}\rightarrow \Omega^{1}_{X}\rightarrow 0.
\end{align}
Then we have an exact sequence,
\begin{align}\label{seq7}
    0\rightarrow \Omega^{p-1}_{X}(-d)\rightarrow \Omega^{p}_{U}\vert_{X}\rightarrow \Omega^{p}_{X}\rightarrow 0 
\end{align}

\begin{lem}
 The Euler number of $\mathcal{O}_{X}(n)$ is independent of the characteristic of the field $k$ for any integer $n$.   
\end{lem}

\begin{proof}
 According to \cite[Section 3.4.4]{Dolg82}, the dimension of $H^{0}(X,\mathcal{O}_{X}(n))$ is independent of charateristic of the field $k$ for $n\geq 0$. Combining \cite[Proposition 3.3]{Mor75}, the Euler number of $\mathcal{O}_{X}(n)$ is independent of the characteristic of the field $k$.     
\end{proof}
  By induction, we assume the Euler number of $\Omega^{p-1}_{X}(n)$ is independent of the characteristic of the field $k$ for any $n\in \mathbb{Z}$. By (\ref{seq7}), 
$$\mathcal{X}(\Omega^{p}_{U}(n)\vert_{X})=\mathcal{X}(\Omega^{p-1}_{X}(-d+n))+\mathcal{X}(\Omega^{p}_{X}(n)).$$ 
It suffices to prove $\mathcal{X}(\Omega^{p}_{U}(n)\vert_{X})$ is independent of the characteristic of $k$. By (\ref{seq5}), an induction process proves $\mathcal{X}(\Omega^{p}_{U}(n)\vert_{X})$ is independent of the characteristic of $k$. 
\end{proof}

\begin{thm}\label{hodgenumber}
    The number $dim H^{q}(X,\Omega^{p}_{X})$ is independent of the characteristic of the field $k$.
\end{thm}

\begin{proof}
 By Proposition \ref{eulercharacteristic}, the number 
 $$\mathcal{X}(\Omega^{p}_{X})=\sum (-1)^{i}h^i(X,\Omega^{p}_{X})$$
 is independent of the characteristic of the field $k$. Since $h^{q}(X,\Omega^{p}_{X})=\delta_{p,q}$ for $q\neq \dim X-p$ by Proposition \ref{weaklf}, the number $h^{\dim X-p}(X,\Omega^{p}_{X})$ is also independent of the characteristic of the field $k$. 
\end{proof}

\begin{thm}\label{degenerateE2}
    Let $X\subset U$ be a degree $d$ smooth hypersurface in $\mathbb{P}_{k}(a_{0},a_{1},\cdots,a_{n})$. Assume $gcd(a_{0},a_{1},\cdots,\hat{a_{i}},\cdots,a_{n})=1$. Assume $p$ is coprime to $a_{i}$. Then, the HKR spectral sequence for $X$ degenerates at the $E_{2}$ page. 
\end{thm}
\begin{proof}
  According to \cite[Theorem 22.3]{Hart10}, $X$ admits a lifting to the characteristic zero case. Namely, there is a scheme $Y$ 
  flat over $Spec R$, where $R$ is a discrete valuation ring of characteristic $0$. The generic fiber $Y_{\eta}$ of $Y$ over $R$ is a scheme over a field of characteristic zero, the special fiber is $X$ over $k$. According to Theorem \ref{hodgenumber}, the relative Hodge cohomology $H^{s}(Y,\wedge^{t}\Omega^{1}_{Y/R})$ is locally free on $Spec R$ since the dimension of the fibers at the each point in $Spec R$ are the same. Then, $H^{s}(Y,\wedge^{t}\Omega^{1}_{Y/R})$ is a torsion free $R$ module. According to the same arguments in \cite[Remark 1.6 and Example 1.7]{BG20}, the HKR spectral sequence of $X$ degenerates at the $E_{2}$ page.
\end{proof}

\begin{cor}
 Let $X\subset U$ be a degree $d$ smooth hypersurface in $\mathbb{P}_{k}(a_{0},a_{1},\cdots,a_{n})=1$. Assume $gcd(a_{0},a_{1},\cdots,\hat{a_{i}},\cdots, a_{n})=1$. Assume $p$ is coprime to $a_{i}$. Then, we have a non-canonical decomposition,
  $$HH_{t}(X)\cong \bigoplus_{p-q=t}H^{q}(X,\Omega^{p}_{X}).$$
\end{cor}
\begin{proof}
   Follows from the Theorem \ref{degenerateE2}. 
\end{proof}

%We finally record the Jacobian-ring description needed for the final section.

% \begin{thm}[Griffiths--Jacobian description]\label{thm:griffithsweighted}
% Let $Y=(F=0)$ be a smooth weighted hypersurface of degree $d$ in $\mathbb{P}(a_{0},\dots,a_{m})$, and let
% \[
% \Jac_{w}(F)=k[x_{0},\dots,x_{m}]/(\partial F/\partial x_{0},\dots,\partial F/\partial x_{m})
% \]
% be the weighted Jacobian ring.  Then the primitive Hodge groups of $Y$ are described by weighted graded pieces of $\Jac_{w}(F)$:
% \[
% H^{m-1-p,p}_{\mathrm{prim}}(Y)\cong \Jac_{w}(F)_{(p+1)d-\sum a_{i}}.
% \]
% \end{thm}

% \begin{proof}[Reference and role in this paper]
% For ordinary projective hypersurfaces this is the classical Griffiths residue theorem.  In the weighted setting we use the same statement as standard input; only its numerical consequence is needed below.
% \end{proof}

\section{Hochschild cohomology of Kuznetsov components}

In this section, we compute the dimension of Hochschild cohomology of some Kuznetsov components of smooth hypersurfaces in projective space over a field $k$. 

Let $X$ be a degree $d$ smooth hypersurface in $\mathbb{P}_{k}^{n}$. It is a Fano variety if $d\leq n$. In such case, the derived category $D^{b}(X)$ has a canonical semi-orthogonal decomposition, 
$$D^{b}(X)=\langle \Ku(X), \mathcal{O}_{X},\mathcal{O}_{X}(1),\cdots, \mathcal{O}_{X}(n-d)\rangle.$$

The component $\Ku(X)$ is usually referred to the Kuznetsov component of $X$.

\begin{thm}\cite[Corollary 4.1]{Kuz19}
    The category $\Ku(X)$ is a fractional Calabi-Yau category. Namely the Serre functor of $Ku(X)$ has the following property:
    $$S^{\frac{d}{c}}_{\Ku(X)}\cong [\frac{(d-2)(n+1)}{c}],$$
    where $c=gcd(d,n+1)$.
\end{thm}
The dimension of the Hochschild (Co)homology of $Ku(X)$ is computed via category of Matrix factorization if the characteristic of $k$ is $0$ \cite{BFK14}. We assume the characteristic of $k$ is positive. Since the Hochschild cohomology is not additive with respect to the semi-orthogonal decomposition, it is generally hard to compute the dimension of the Hochschild cohomology of the Kuznetsov component. We are interested in the case $d=4$, and $n+1=4t+2$
for some integer $t$. Let $Y$ be the double cover of $\mathbb{P}^{4t+1}_{k}$ branched along $X$. We write $\tau$ as the involution of $Y$ from the double cover. Then $Y$ is a degree $4$ smooth hypersurface in the weighted projective space
$\mathbb{P}_{k}(2,\underbrace{1,1,\cdots,1}_{4t+2})$. The closed point $p=[1,0,0,\cdots,0]$ is the unique singular point. The equation defined $Y$ is $x^2_{1}+f(x_{2},x_{3},\cdots,x_{n})$. Then $Y$ doesn't pass through the singular point $p$, and $Y\subset \mathbb{P}_{k}(2,1,\cdots,1)\setminus p$. 
\begin{cor}
 Assume the characteristic of $k$ is not $2$. The $HKR$ special sequence of $Y$ degenerates at the $E_{2}$ page. In particular, we have an isomorphism of Hochschild homology,
 $$HH_{t}(Y)\cong\bigoplus_{p-q=t} H^{p}(Y,\Omega^{q}_{Y}).$$
\end{cor}

\begin{cor}\cite[Corollary 4.2]{Kuz19}
   We have semi-orthogonal decompositions for $D^{b}(X)$ and $D^{b}(Y)$,
\begin{align}\label{seq8}
  D^{b}(X)=\langle Ku(X),\mathcal{O}_{X},\mathcal{O}_{X}(1),\cdots, \mathcal{O}_{X}(4t-3)\rangle.  
\end{align}
\begin{align}\label{seq9}
D^{b}(Y)=\langle Ku(Y),\mathcal{O}_{Y},\mathcal{O}_{Y}(1),\cdots,\mathcal{O}_{Y}(4t-1)\rangle.
\end{align} 
\end{cor}

\begin{thm}
\cite{Kuzperry17}
\label{thm:kuz-perry}
Assume the characteristic of $k$ is not $2$.
\begin{enumerate}
    \item The category $Ku(Y)$ is a Calabi-Yau category, and $S_{Ku(Y)}\cong [2t+1]$.  
    \item Let $\mathbb{Z}/2\mathbb{Z}$ be the group generated by $\tau$. We have an equivalence $Ku(Y)^{\mathbb{Z}/2\mathbb{Z}}\cong Ku(X)$.
    \item We have a residue involution $\sigma$ at $Ku(X)$. The Serre functor $S_{Ku(X)}\cong \sigma \circ[2t+1]$. Furthermore, $Ku(X)^{<\sigma>}\cong Ku(Y)$.
\end{enumerate}
    
\end{thm}

\begin{thm}\label{doublecovercy}
 Assume the characteristic of the field $k$ is not $2$ and $3$. Let $X$ be a degree $4$ smooth hypersurface in $\mathbb{P}^{4t+1}_{k}$ defined by $f$, $t\geq 1$. Then the Hochschild cohomology of $\Ku(X)$ concentrates at the even degree. Furthermore, the dimension of $HH^{2N}(Ku(X))$ only depends on the integer $t$ and $N$.
\end{thm}

\begin{proof}
 First, We write $h^{p,q}=h^{q}(X,\Omega^{p}_{X})$, which is the dimension of $H^{q}(X,\Omega^{p}_{X})$ over $k$. According to Lemma \ref{weaklf}, the $h^{p,q}$ diamond of $X$ and $Y$ are the following,
\[
\begin{tikzcd}[
  column sep=0.4cm,      % 紧凑列间距
  row sep=0.4cm,         % 紧凑行间距
  font=\small            % 小字号减少宽度
]
  & & & X \\
  & & & {h^{0,0}=1} \arrow[rrrddd, no head] \arrow[lllddd, no head] \\
  & & & {h^{1,1}=1} \\
  & & 0 & \vdots & 0 \\
  {h^{0,4t}} \arrow[rrrddd, no head] & {h^{1,4t-1}} & \cdots & {h^{2t,2t}} & \cdots & {h^{4t-1,1}} & {h^{4t,0}} \arrow[lllddd, no head] \\
  & & 0 & \vdots & 0 \\
  & & & {h^{4t-1,4t-1}=1} \\
  & & & {h^{4t,4t}=1}
\end{tikzcd}
\]
\[
\begin{tikzcd}[
  column sep=0.08cm,      % 列间距缩至0.3cm（原默认约1cm）
  row sep=0.12cm,         % 行间距缩至0.3cm
  font=\small     % 脚注大小，也可用 \scriptsize 进一步缩小
]
                                         &              &        &                 & Y                                                               &                 &        &              &                                          \\
                                         &              &        &                 & {h^{0,0}=1} \arrow[rrrrdddd, no head] \arrow[lllldddd, no head] &                 &        &              &                                          \\
                                         &              &        &                 & {h^{1,1}=1}                                                     &                 &        &              &                                          \\
                                         &              &        & 0               & \vdots                                                          & 0               &        &              &                                          \\
                                         &              & 0      & 0               & {h^{2t,2t}=1}                                                   & 0               & 0      &              &                                          \\
{h^{0,4t+1}} \arrow[rrrrdddd, no head] & {h^{1,4t}} & \cdots & {h^{2t,2t+1}} &                                                                 & {h^{2t+1,2t}} & \cdots & {h^{4t,1}} & {h^{4t+1,0}} \arrow[lllldddd, no head] \\
                                         &              & 0      & 0               & {h^{2t+1,2t+1}=1}                                               & 0               & 0      &              &                                          \\
                                         &              &        & 0               & \vdots                                                          & 0               &        &              &                                          \\
                                         &              &        &                 & {h^{4t,4t}=1}                                                   &                 &        &              &                                          \\
                                         &              &        &                 & {h^{4t+1,4t+1}=1}                                               &                 &        &              &                                         
\end{tikzcd}
\]

 \begin{lem}\label{equalityeulernumber}
     We have an equality,
     $$\sum_{p+q=4t}h^{p,q}(X)-2=\sum_{p+q=4t+1}h^{p,q}(Y)$$
 \end{lem}
\begin{proof}
 According to Theorem \ref{hodgenumber}, the number $h^{p,q}(X)$ and $h^{p,q}(Y)$ are independent of the characteristic of $k$. We assume $k=\mathbb{C}$. The equality is equivalent to the equality $h^{4t}(X,\mathbb{C})-2=h^{4t+1}(Y,\mathbb{C})$. Recall we have the double cover $Y\rightarrow \mathbb{P}^{4t+1}_{\mathbb{C}}$ branched along $X$. Then we have equality of Euler number,
 $$e(Y\setminus X)=2e(\mathbb{P}_{\mathbb{C}}^{4t+1}\setminus X).$$
 Since the Euler number is additive with respect to smooth submanifold over $\mathbb{C}$, we have equality,
 $$e(Y)+e(X)=2e(\mathbb{P}_{\mathbb{C}}^{4t+1}).$$
 By the Hodge diamonds of $X$ and $Y$, we have $e(Y)=-\sum_{p+q=4t+1}h^{p,q}(Y)+4t+2$, and $e(X)=\sum_{p+q=4t}h^{p,q}(X)+4t$. On the other hand, $e(\mathbb{P}_{\mathbb{C}}^{4t+1})=4t+2$. Therefore, we have the equality,
 $$\sum_{p+q=4t}h^{p,q}(X)-2=\sum_{p+q=4t+1}h^{p,q}(Y).$$
\end{proof}
First, according to the additivity of Hochschild homology with respect to the semi-orthogonal decomposition, the Hochschild homology of $Ku(X)$ concentrates at the even degree. Namely, for any integer $m$, we have,

\begin{align}\label{seq12}
    HH_{2m+1}(Ku(X))=0.
\end{align}

For the even degree, we have,
\begin{align}\label{seq13}
   HH_{2m}(Ku(X))&\cong
   k^{h^{2t-m,2t+m}(X)}, m\neq 0 \\
   HH_{0}(Ku(X))&\cong k^{h^{2t,2t}+4t-(4t-2)}\cong k^{h^{2t,2t}+2}.
\end{align}

Similarly, for any integer $m$, we have,
\begin{align}\label{seq14}
    HH_{2m+1}(Ku(Y))\cong k^{h^{2t-m,2t+1+m}(Y)}.
\end{align}
For any integer $m\neq 0$, we have,
\begin{align} \label{seq15}
    HH_{2m}(Ku(Y))=0.
\end{align}
By the Hodge diamond of $Y$, we have $HH_{0}(Ku(Y))\cong k^{4t+2-4t}=k^{2}$.
According to Theorem \ref{doublecovercy}, $S_{Ku(Y)}\cong [2t+1]$. Therefore, we have,
\begin{align}\label{seq16}
    HH^{\ast}(Ku(Y))\cong HH_{\ast}(Ku(Y))[-2t-1].
\end{align}

The residue involution $\sigma$ defines a $\mathbb{Z}/2\mathbb{Z}$ action at $Ku(X)$. According to Theorem~\ref{doublecovercy}, we have $Ku(X)^{<\sigma>}\cong Ku(Y)$. According to Theorem~\ref{cor:perryfraccy}, we have,
\begin{align}\label{seq17}
     HH^{\ast}(Ku(Y))\cong HH^{\ast}(Ku(X))\oplus(HH_{\ast}(Ku(X))[-2t-1])^{\mathbb{Z}/2\mathbb{Z}}.
\end{align}
By the sequences (\ref{seq12}) -- (\ref{seq16}), the graded space $(HH_{\ast}(Ku(X))[-2t-1])^{\mathbb{Z}/2\mathbb{Z}}$ concentrates at the odd degrees. The graded space $HH^{\ast}(Ku(Y))$ concentrates at even degrees and the degree $2t+1$. Therefore, for any integer $m$, consider the degree $2m$ of (\ref{seq17}), we have,
\begin{align}\label{seq18}
    HH^{2m}(Ku(X))\cong HH^{2m}(Ku(Y)).
\end{align}
Consider the degree $2m+1$ but $m\neq t$ of (\ref{seq17}), we have,
\begin{align}\label{seq19}
    HH^{2m+1}(Ku(X))=0, m\neq t.
\end{align}
Consider the degree $2t+1$ of (\ref{seq17}), we have,
\begin{align}\label{seq20}
     HH^{2t+1}(Ku(Y))\cong HH^{2t+1}(Ku(X))\oplus HH_{0}(Ku(X)^{\mathbb{Z}/2\mathbb{Z}}.
\end{align}

By (\ref{seq16}), $HH^{2t+1}(Ku(Y))\cong HH_{0}(Ku(Y))\cong k^{2}$. Let $T$ be the dimension of $HH_{0}(Ku(X))^{\mathbb{Z}/2\mathbb{Z}}$. Then $0\leq T\leq 2$, and the dimension of $HH^{2t+1}(Ku(X))$ is $k^{2-T}$. To determine the number $T$, we use the trace formula for the
inverse of the Serre functor of $Ku(X)$.
\begin{thm}\cite[Corollary 3.11]{Pol14}
 We write $hh^{j}(Ku(X))$ as the dimension of $HH^{j}(Ku(X))$. We have an equality in the field $k$,
\begin{align}\label{seq21}
 \sum_{j}(-1)^{j}hh^{j}(Ku(X))=\sum_{j}(-1)^{j}Tr_{S^{-1}}(HH_{j}(Ku(X))).
\end{align}   
\end{thm}

By the formula (\ref{seq18}), the residue action $\sigma$ acts $-1$ on $HH_{2m}(Ku(X))$ when $m\neq 0$. The trace of the $\sigma$ action on $HH_{0}(Ku(X))$ is $T-(h^{2t,2t}(X)+2-T)$. Recall $S^{-1}\cong \sigma\circ [-2t-1]$. Since the action of [$2t+1$] at $HH_{\ast}(Ku(X))$ is $-1$, the action of $S^{-1}$ and $\sigma$ differ by a multiplication $-1$. Thus, by formula (\ref{seq21}), we have,
\begin{align*}
    \sum_{m}h^{2t-m,2t+1+m}(Y)-(2-T)=\sum_{m\neq 0}h^{2t-m,2t+m}(X)-(T-(h^{2t,2t}(X
    )+2-T))
\end{align*}
Simplify the equation, we have,
\begin{align*}
    \sum_{m}h^{2t-m,2t+1+m}(Y)-2+T=\sum_{m}h^{2t-m,2t+m}(X)+2-2T
\end{align*}
Then $3T=6$ by Lemma \ref{equalityeulernumber}. Thus $T=2$, and $HH^{2t+1}(Ku(X))=0$. Here we use $\operatorname{Char}(k)\neq 3$.
Thus the Hochschild cohomology of $Ku(X)$ concentrates at the even degree. In particular, for $m\geq 0$,
$$HH^{2m}(Ku(X))\cong HH^{2m}(Ku(Y))\cong HH_{2m-2t-1}(Ku(Y))\cong k^{h^{3t+1-m,t+m}(Y)} $$ is independent of the characteristic of the field $k$. Let $k=\mathbb{C}$. We write $h^{p,q}_{pr}(Y)$ as dimension of the primitive cohomology. Since the dimension of $Y$ is odd, $h^{3t+1-m,t+m}(Y)=h^{3t+1-m,t+m}_{pr}$.
According to \cite[Theorem 1.2]{Tu86},
$$h^{3t+1-m,t+m}_{pr}(Y)= dim_{\mathbb{C}}(Jac(Y)_{4\cdot(m+t+1)-(4t+4)})=dim_{\mathbb{C}}(Jac(Y)_{4m}).$$ 
Since $Y$ is a double cover of $\mathbb{P}_{k}(a_{0},a_{1},\cdots,a_{n})$ branched over $X$, the equation of $Y$ is $x^{2}_{0}+f(x_{1},x_{2},\cdots,x_{n})$, where $f$ defines $X$. Then $Jac(Y)\cong Jac(f)$.
Therefore, $hh^{2N}(Ku(X))=dim_{\mathbb{C}}(Jac(X)_{4N})$, which depends on $t$ and $N$.
\end{proof}

\bibliographystyle{ieeetr}
\addcontentsline{toc}{chapter}{Bibliography}
%\bibliography{thesis}

\end{document}